\documentclass[11pt]{article}

\usepackage[letterpaper, left=30mm, right=30mm, top=30mm, bottom=30mm]{geometry}
\usepackage{amsmath, amssymb, amsfonts, amsthm}
\usepackage{tikz}
\usepackage{multicol}
\usepackage{graphicx}
\usepackage{subcaption}
\usepackage{adjustbox}
\usepackage{setspace}
\usepackage{listings}
\usepackage{xcolor}
\usepackage{array}
\usepackage{booktabs}

\newtheorem{theorem}{Theorem}
\newtheorem{lemma}{Lemma}
\newtheorem{proposition}{Proposition}
\newtheorem{fact}{Fact}
\newtheorem{conjecture}{Conjecture}

\title{\textbf{Advances on Class 0 Pebbling Properties in Kneser Graphs}}

\author{
Selin Deniz Akdogan\quad Carl Yerger
}

\date{} 

\begin{document}

\maketitle

\begin{abstract}
This paper investigates a conjecture of Hurlbert stating that all Kneser graphs of the form $K(2t+1,t)$ for $t\geq 3$ are Class 0 graphs. We look at two of the smallest cases when $t=3$ and $t=4$. We improve the known pebbling upper bound of $K(7,3)$ to 35, proving that it is Class 0. We also improve the upper bound for the pebbling number of $K(9,4)$ to 139. For each of these results, we use custom weight function strategies. Lastly, we automate calculating the pebbling bound for all Kneser graphs of the form $K(2t+1,t)$ by presenting code that gives the upper bound for any $t\geq 4$ obtained from generalized tree structure weight function strategies.
\end{abstract}

\section{Introduction}

Graph pebbling describes a set of optimization problems in graph theory, where the aim is to place a pebble on an arbitrary target vertex of the graph through a series of pebbling steps. The field attracts considerable attention not only due to its real-life applications, such as network optimization and transportation \cite{Pulaj}, but also due to its theoretical appeal. Determining the pebbling number of large graphs is computationally difficult, as the number of configurations grows extremely quickly. This motivates mathematicians to develop creative and novel techniques to determine the pebbling number or find its bounds. Several methods are used to obtain results in this field such as bilevel programming \cite{Pulaj} and mixed-integer linear programming \cite{Flocco}. As shown in \cite{Clark}, deciding whether the pebbling number of $G$ is at most $k$ is $\Pi_2$-complete.  

The pebbling number of a graph $G$, denoted $\pi(G)$, is the minimum number of pebbles required such that, given any initial configuration of the pebbles and any vertex $v$, a pebble can be placed on $v$ through a sequence of pebbling steps. A more detailed explanation is given in Section 2.

Many graphs are of particular interest in pebbling because they serve as potential counterexamples to conjectures. For instance, researchers have suggested that Lemke graphs are candidates for disproving Graham's conjecture \cite{Bekmetjev}. As will be further explained in Section 2, it has been conjectured by Hurlbert in numerous talks \cite{Adauto} that whenever $m \ge 2t+1$, the graph $K(m,t)$ is Class 0. Intuitively, if this conjecture was false, the likely counterexample would be the sparsest connected Kneser graphs, namely when $m=2t+1$. For this reason, we investigate the graphs of the form $K(2t+1,t)$. The graph $K(3,1)$ is a triangle and is Class 0 since it is a complete graph. The graph $K(5,2)$ is the Petersen graph, which is also Class 0, as proved in \cite{Hurlbert}. Therefore, we focus on the specific graphs $K(7,3)$ and $K(9,4)$ as the smallest open cases and establish improved bounds for their pebbling numbers.

In Section 2, we talk more about graph pebbling and present several known results for pebbling. In Section 3, we introduce the Weight Function Lemma and other relevant lemmas. Section 4 reviews the primary reference for this work and the methods used. In Section 5, we present our improved bounds for $K(7,3)$ and $K(9,4)$. Finally, in Section 6, we discuss future work and present a conjecture.

\section{Graph Pebbling}
\textbf{Graph pebbling} is a well-studied optimization problem in graph theory concerned with the movement of pebbles on connected graphs through pebbling steps. For a connected graph $G$, the objective is to determine the minimum number of pebbles required so that from any initial configuration, we can move a pebble to any vertex $r\in V(G)$. The \textbf{diameter} of graph G is $D(G)=\max\{d(a,b): a,b\in V(G)\}$; and $n(G)=|V(G)|$ denotes the number of vertices in $G$.
\begin{fact}
   
    \cite{Chan} Let $D(G)$ be the diameter of $G$. Then $\max\{ n(G), 2^{D(G)} \} \leq \pi(G).$
\end{fact}
%
%
%

If a graph $G$ has pebbling number $\pi(G)=n(G)$, then $G$ is called \textbf{Class 0}. Below are some important results regarding Class 0 graphs.

\begin{theorem}
    \cite{HurlbertSurvey} If G is 3-connected and has diameter 2, then $\pi(G)=n(G)$.
\end{theorem}
It is known that for any fixed $p\in(0,1)$, the probability of the random graph $G(n,p)$ being 3-connected and having diameter 2 tends to 1 as $n$ tends to infinity. This implies that almost all graphs are Class 0 \cite{HurlbertSurvey}. These results suggest that highly connected graph families often show Class 0 behavior. Kneser graphs are highly symmetric and connected family of graphs, so it is natural to investigate whether they also satisfy this property. A theorem on Class 0 behavior in Kneser graphs is as follows:
\begin{theorem}
    \cite{HurlbertSurvey} For any constant $c>0$, there is an integer $t_0$ such that, for $t>t_0$, $s\geq c\left(\frac{t}{log_2t}\right)^{\frac{1}{2}}$, and $n=2t+s$, we have that $K(n,t)$ is Class 0.
\end{theorem}
This theorem shows that sufficiently dense Kneser graphs are Class 0. Therefore, we focus on Kneser graphs of form $K(2t+1, t)$, which are the sparsest cases to examine and so the potential counterexamples to the following conjecture:
\begin{conjecture}
    \cite{Adauto}\cite{Clarke}  If $m\geq 2t+1$, then $K(m,t)$ is Class 0.
\end{conjecture}

\section{Weight Functions} 
The Weight Function Lemma was invented by Hurlbert \cite{Hurlbert} and used to find the upper bounds for pebbling numbers through linear programming. In some cases, such as the Petersen graph, it can obtain the exact pebbling number.

In this method, we first select a vertex $r$ as the root and select tree subgraphs of a graph $G$ rooted at vertex $r$. Such a tree structure with the associated weight function is called an $\textit{\textbf{r}}$\textbf{-strategy}. We then place weights on the vertices of this tree as follows. For any vertex $v$ in this tree, the \textbf{parent} of this vertex is the vertex $v'$ adjacent to $v$ such that $d(r,v')+1=d(r,v)$. Let $w$ be the weight function for the tree subgraph $T$. Then we assign $w(v)=0$ for all $v \notin V(T)$, $w(v')\geq 2 w(v)$ for every non-root vertex $v \text{ with parent } v'\not=r$, and the root remains unweighted, i.e. $w(r)=0$. The weights assigned to vertices are non-negative real numbers that satisfy these constraints. The weight of a configuration $C$ is then the sum of all weights across the vertices of the graph:

   \[ w(C)=\sum_{v\in V(G)} C(v) w(v).\]

Let $J_r$ denote the configuration on any rooted graph $(G,r)$ with $0$ pebbles on the root and $1$ pebble on every vertex different from root. Now we present the Weight Function Lemma. The following proof is an alternative proof we present for the lemma. The original proof by Hurlbert can be found in \cite{Hurlbert}. In our alternative proof, we rely on the invariant that total configuration weight is preserved under pebbling steps. This invariant is used repeatedly in the proofs of our results in Section 5.

\begin{lemma}[Weight Function Lemma]
\cite{Hurlbert}
Let $(T,w)$ be an $r$-strategy of the rooted graph $(G,r)$, and suppose that $C$ is an $r$-unsolvable configuration on $G$. Then $w(C)\leq w(J_r)$.
\end{lemma}

\begin{proof}
A pebbling move from a non-root vertex $v$ to its parent $v'$ removes two pebbles from $v$ and adds one pebble to $v'$. The change in the total configuration weight $\Delta w$ is $\Delta w = w(v') - 2w(v)$. Since the weights are defined by $w(v') = 2w(v)$, the change in weight is $\Delta w = 2w(v) - 2w(v) = 0$.
Thus, the value of $w(C)$ does not change after making a pebbling move from a vertex to its parent.

Assume, for the sake of contradiction, that there exists an $r$-unsolvable configuration $C$ such that $w(C) > w(J_r)$. Since $w(C) > w(J_r)$, there must exist at least one vertex $v$ with $C(v) \geq 2$, meaning we have a pebbling move possible. If every vertex had at most one pebble, then the maximum possible weight would be $w(J_r)$, i.e. $w(C)\leq w(J_r)$.

Now, make a pebbling move from $v$ to its parent $v'$. We have the new configuration $C'$ such that $w(C')>w(J_r)$. This means, we once again have a vertex with at least 2 pebbles, and so another pebbling move is possible. We can repeatedly make pebbling moves, always progressing pebbles toward the root $r$. Since $T$ is a finite graph, any sequence of pebbling moves must eventually end.

When the process terminates, the resulting configuration $C_{\text{final}}$ either has  a pebble on the root $r$, contradicting the assumption that $C$ was $r$-unsolvable; or no more moves are possible, and no pebble has reached $r$. This means $C(v) \leq 1$ for all $v \in V(T) \setminus \{r\}$. If the process terminates in the second case, the final configuration $C_{\text{final}}$ must satisfy $w(C_{\text{final}}) \leq w(J_r)$.

However, because the total weight $w(C)$ does not change under pebbling moves, $w(C) = w(C_{\text{final}})$. Then, in Case 2, we obtain, $w(C) = w(C_{\text{final}}) \leq w(J_r)$. This is a contradiction of our initial assumption that $w(C_{\text{initial}}) > w(J_r)$.

Notice that the weight function associated with tree structures are defined by $w(v')\geq 2 w(v)$ for every non-root vertex $v \text{ with parent } v'\not=r$. In this proof, we assumed that $w(v')=2 w(v)$ for every non-root vertex $v \text{ with parent } v'\not=r$. Now assume that $w(v')>2 w(v)$ for some non-root vertex $v \text{ with parent } v'\not=r$. In this case, a pebbling move from $v$ to $v'$ would remove two pebbles from $v$ and add one pebble to $v'$. This causes $w(C)$ to be decrease by $2w(v)$ and increase by $w(v')$. But since $w(v')>2 w(v)$, the new configuration's weight after the move $w(C')$ is greater than $w(C)$. And since $w(C)>w(J_r)$ by assumption, we have $w(C')>w(J_r)$. Therefore, we can apply the same arguments for such weight function as well and reach the same contradiction.

Therefore, any $r$-unsolvable configuration $C$ must satisfy $w(C) \leq w(J_r)$.
\end{proof}

Originally an $r$-strategy in the Weight Function Lemma referred to a directed tree rooted at $r$ and the weight function associated with it as explained. However, the only assumption we need to calculate the upper bound from a strategy is the inequality $w(C) \leq w(J_r)$. Because of this, later work showed that certain non-tree structures, such as lollipop graphs \cite{Cranston}, are also valid strategies. Therefore, in \cite{Yang}, the authors redefined the lemma by stating that a weight function strategy is valid if and only if for all unsolvable configurations $C$, $w(C) \leq w(J_r)$. We regard a rooted subgraph as a valid $r$-strategy whenever it is proven to satisfy the inequality of the Weight Function Lemma. We formally introduce the revised Weight Function Lemma as follows. 
\begin{lemma} [Revised Weight Function Lemma]
    Let $T$ be a subgraph of $G$ rooted at $r$, with associated weight function $w$. Then, $(T, w)$ is a valid weight function strategy if and only if for any $r$-unsolvable configuration $C$, $w(C) \leq w(T)$.
\end{lemma} 

    Assume that a strategy associated with a weight function $w$ is valid, i.e. for any unsolvable configuration $C$, we have $w(C)\leq w(J_r)$. Let $m=\min\{w(v): v\in V(G), v\not=0\}$. Note that if we have $x$ pebbles in a configuration $C$, the minimum $w(C)$ is obtained when all pebbles are on the vertices with the smallest weight. Hence for any configuration $C$ with $x$ pebbles, we have $w(C)\geq x\cdot m$. Then, if we have $x\cdot m> w(J_r)$, then $w(C)> w(J_r)$, which implies that $C$ is solvable by the assumption.

In this sense, we obtain the upper bound on pebbling number by solving for $x$, and we get the bound as $\left\lfloor\frac{w(J_r)}{m}\right\rfloor+1$. This ensures that $x\cdot m > w(J_r)$, so any configuration with $\left\lfloor\frac{w(J_r)}{m}\right\rfloor+1$ pebbles is solvable. This provides the upper bound on the pebbling number.

For any subgraph to be used as Weight Function strategy, we must show that the inequality in the Weight Function Lemma holds for the structure. An important concept is the \textbf{conic combination}. Let $\{w_i\}_{i=1}^n$ be a collection of valid weight functions. A conic combination of these functions is a new function $q$ defined by
\[
w(v) = \sum_{i=1}^n c_i \, w_i(v) \quad \text{for all } v \in V(G)
\]
where the coefficients $c_i$ are nonnegative real numbers. Yang et al. present the following lemma in \cite{Yang}:
\begin{lemma}[Conic Lemma]
\cite{Yang} Let $G$ be a graph rooted at $r$, and let $w$ be a weight function on $G$ that is a \emph{conic combination} of valid weight functions on connected subgraphs of $G$ rooted at $r$, such that $w(v) > 0$ for each $v \neq r$. Then $w$ is valid.
\end{lemma}

The Uniform Covering Lemma is another important result regarding weight functions. Note that here, $\pi(G,r)$ is the minimum number of pebbles needed such that any initial configuration $C$ with $\pi(G,r)$ pebbles is $r$-solvable. It presents a condition to prove that a graph is Class 0; for example it is used for the proof of the pebbling number of the Petersen graph.
\begin{lemma} [Uniform Covering Lemma]
\cite{Hurlbert} Let $G$ be a graph on $n$ vertices with $r\in V(G)$. If some collection of $r$-strategies $\{(T_i,w_i)\}_{i=1}^{k}$ has the property that there is a constant $c$ such that, for every $v\in V(G)-\{r\}$, we have $\sum_{i=1}^k w_i(v)=c$, then $\pi(G,r)=n$.
\end{lemma}

This lemma shows that if we can assign a constant weight to every non-root vertex of a graph through weight functions, then we obtain the total sum as $n\cdot c$, which yields the upper bound as $\left\lfloor\frac{(n-1)\cdot c}{c}\right\rfloor+1=(n-1)+1=n$, proving that the graph is Class 0.\\

\section{Kneser Graphs}
Let $n,t\in \mathbb{N}$ with $t\leq n$. A \textbf{Kneser graph} $K(n,t)$ is a graph whose vertex set is defined as $V(K(n,t)) = \{ A : |A| = t , A \subseteq S\}$ where $S$ is a set with $n$ elements. The edge set is defined as $E(K(n,t)) = \{ AB : A,B \in V(K(n,t)), A \cap B = \emptyset \}$.  Kneser graphs are connected, highly symmetric, and regular, which allows us to understand their global behaviors even for the graphs with large size. On the other hand, they are relatively sparse, especially $K(2t+1,t)$, which makes them interesting to explore in terms of pebbling.   The smallest Kneser graph of the form $K(2t+1,t)$ is the Petersen graph when $t=2$. When $t=1$, the graph is a triangle, and since it is a complete graph, it is Class 0. As mentioned previously, the Petersen graph is also Class 0 \cite{Hurlbert}.

It is known that all Kneser graphs with diameter 2 and connectivity at least 3 are Class 0 \cite{Clarke}. It is still an open problem whether Kneser graphs with diameter at least 3 are Class 0 \cite{HurlbertSurvey}.  The Kneser graph $K(2t+1,t)$ has diameter $t$ \cite{Valencia}, so we are focusing on graphs with $t\geq 3$.

\begin{figure}[h]
    \centering
\begin{tikzpicture}[
    scale=0.9,
    every node/.style={transform shape},
    vnode/.style={circle, draw=gray!80, thick, fill=white, inner sep=0pt, minimum size=7.5mm, font=\small},
    gray line/.style={gray!70, thick},
    red line/.style={red!80!black, line width=1.8pt},
    red text/.style={red!80!black, font=\small}
]


\node[vnode, label=left:\textcolor{red}{$r$}] (v123) at (0,0) {123};

\node[vnode] (v456) at (1.5, 4.5) {456};
\node[vnode, label=left:\textcolor{red}{16}] (v457) at (1.5, 1.5) {457};
\node[vnode] (v467) at (1.5, -1.5) {467};
\node[vnode] (v567) at (1.5, -4.5) {567};

\node[vnode, label=right:\textcolor{red}{\ 2}] (v127) at (3.2, 6.6) {127};
\node[vnode, label=right:\textcolor{red}{\ 2}] (v137) at (3.2, 5.4) {137};
\node[vnode, label=right:\textcolor{red}{\ 2}] (v237) at (3.2, 4.2) {237};

\node[vnode, label=left:\textcolor{red}{8\ }] (v126) at (3.2, 3.0) {126};
\node[vnode, label=left:\textcolor{red}{8\ }] (v136) at (3.2, 1.8) {136};
\node[vnode, label=left:\textcolor{red}{8\ }] (v236) at (3.2, 0.6) {236};

\node[vnode, label=right:\textcolor{red}{\ 2}] (v125) at (3.2, -0.6) {125};
\node[vnode, label=right:\textcolor{red}{\ 2}] (v135) at (3.2, -1.8) {135};
\node[vnode, label=right:\textcolor{red}{\ 2}] (v235) at (3.2, -3.0) {235};

\node[vnode] (v124) at (3.2, -4.2) {124};
\node[vnode] (v134) at (3.2, -5.4) {134};
\node[vnode] (v234) at (3.2, -6.6) {234};

\node[vnode, label=left:\textcolor{red}{4\ }] (v345) at (5.2, 4) {345};
\node[vnode, label=left:\textcolor{red}{4\ }] (v245) at (5.2, 3) {245};
\node[vnode, label=left:\textcolor{red}{4\ }] (v145) at (5.2, 2) {145};

\node[vnode, label=left:\textcolor{red}{4\ }] (v347) at (5.2, 1) {347};
\node[vnode, label=left:\textcolor{red}{4\ }] (v247) at (5.2, 0) {247};
\node[vnode, label=left:\textcolor{red}{4\ }] (v147) at (5.2, -1) {147};

\node[vnode, label=right:\textcolor{red}{\ 2}] (v367) at (5.2, -2) {367};
\node[vnode, label=right:\textcolor{red}{\ 2}] (v267) at (5.2, -3) {267};
\node[vnode, label=right:\textcolor{red}{\ 2}] (v167) at (5.2, -4) {167};

\node[vnode, label=right:\textcolor{red}{\ 2}] (v356_top) at (5.2, 7) {356};
\node[vnode, label=right:\textcolor{red}{\ 2}] (v256_top) at (5.2, 6) {256};
\node[vnode, label=right:\textcolor{red}{\ 2}] (v156_top) at (5.2, 5) {156};

\node[vnode] (v356_bot) at (5.2, -5) {356};
\node[vnode] (v256_bot) at (5.2, -6) {256};
\node[vnode] (v156_bot) at (5.2, -7) {156};

\node[vnode, label=right:\textcolor{red}{\ 2}] (v346) at (8, 2.5) {346};
\node[vnode, label=right:\textcolor{red}{\ 2}] (v246) at (8, 1.5) {246};
\node[vnode, label=right:\textcolor{red}{\ 2}] (v146) at (8, 0.5) {146};

\node[vnode, label=left:\textcolor{red}{4\ }] (v357) at (8, -0.5) {357};
\node[vnode, label=left:\textcolor{red}{4\ }] (v257) at (8, -1.5) {257};
\node[vnode, label=left:\textcolor{red}{4\ }] (v157) at (8, -2.5) {157};


\draw[gray line] (v123) -- (v456);
\draw[gray line] (v123) -- (v467);
\draw[gray line] (v123) -- (v567);

\draw[gray line] (v456) -- (v127);
\draw[gray line] (v456) -- (v137);
\draw[gray line] (v456) -- (v237);

\draw[gray line] (v467) -- (v125);
\draw[gray line] (v467) -- (v135);
\draw[gray line] (v467) -- (v235);

\draw[gray line] (v567) -- (v124);
\draw[gray line] (v567) -- (v134);
\draw[gray line] (v567) -- (v234);

\draw[red line] (v127) -- (v345);
\draw[gray line] (v127) -- (v356_top);
\draw[gray line] (v127) -- (v346);
\draw[red line] (v137) -- (v245);
\draw[gray line] (v137) -- (v256_top);
\draw[gray line] (v137) -- (v246);
\draw[red line] (v237) -- (v145);
\draw[gray line] (v237) -- (v156_top);
\draw[gray line] (v237) -- (v146);

\draw[red line] (v125) -- (v347);
\draw[gray line] (v125) -- (v367);
\draw[gray line] (v125) -- (v346);
\draw[red line] (v135) -- (v247);
\draw[gray line] (v135) -- (v267);
\draw[gray line] (v135) -- (v246);
\draw[red line] (v235) -- (v147);
\draw[gray line] (v235) -- (v167);
\draw[gray line] (v235) -- (v146);

\draw[gray line] (v124) -- (v356_bot);
\draw[gray line] (v124) -- (v357);
\draw[gray line] (v124) -- (v367);
\draw[gray line] (v134) -- (v256_bot);
\draw[gray line] (v134) -- (v257);
\draw[gray line] (v134) -- (v267);
\draw[gray line] (v234) -- (v156_bot);
\draw[gray line] (v234) -- (v157);
\draw[gray line] (v234) -- (v167);

\draw[red line] (v346) to[out=-30, in=30] (v157);
\draw[gray line] (v346) to[out=-40, in=35] (v257);
\draw[gray line] (v246) to[out=-35, in=40] (v157);
\draw[red line] (v246) to[out=-50, in=30] (v357);
\draw[red line] (v146) to[out=-30, in=50] (v257);
\draw[gray line] (v146) to[out=-50, in=50] (v357);

\draw[red line] (v123) -- (v457);
\draw[red line] (v457) -- (v126);
\draw[red line] (v457) -- (v136);
\draw[red line] (v457) -- (v236);

\draw[red line] (v126) -- (v345);
\draw[red line] (v126) -- (v347);
\draw[red line] (v126) -- (v357);
\draw[red line] (v136) -- (v245);
\draw[red line] (v136) -- (v247);
\draw[red line] (v136) -- (v257);
\draw[red line] (v236) -- (v145);
\draw[red line] (v236) -- (v147);
\draw[red line] (v236) -- (v157);



\draw[red line] (v147) to[out=30, in=-30] (v256_top);
\draw[red line] (v247) to[out=30, in=-30] (v356_top);
\draw[red line] (v347) to[out=50, in=-50] (v156_top);
\draw[red line] (v267) to[out=40, in=-50] (v345);
\draw[gray line] (v167) to[out=35, in=-35] (v345);
\draw[red line] (v167) to[out=45, in=-45] (v245);
\draw[gray line] (v367) to[out=50, in=-55] (v245);
\draw[red line] (v367) to[out=60, in=-60] (v145);
\draw[gray line] (v267) to[out=50, in=-50] (v145);
\draw[gray line] (v256_bot) to[out=40, in=-50] (v347);
\draw[gray line] (v156_bot) to[out=40, in=-50] (v247);
\draw[gray line] (v356_bot) to[out=40, in=-40] (v147);

\end{tikzpicture}
\caption{$K(7,3)$ taken from \cite{Adauto}}

    \label{fig:combined_k73}
\end{figure}
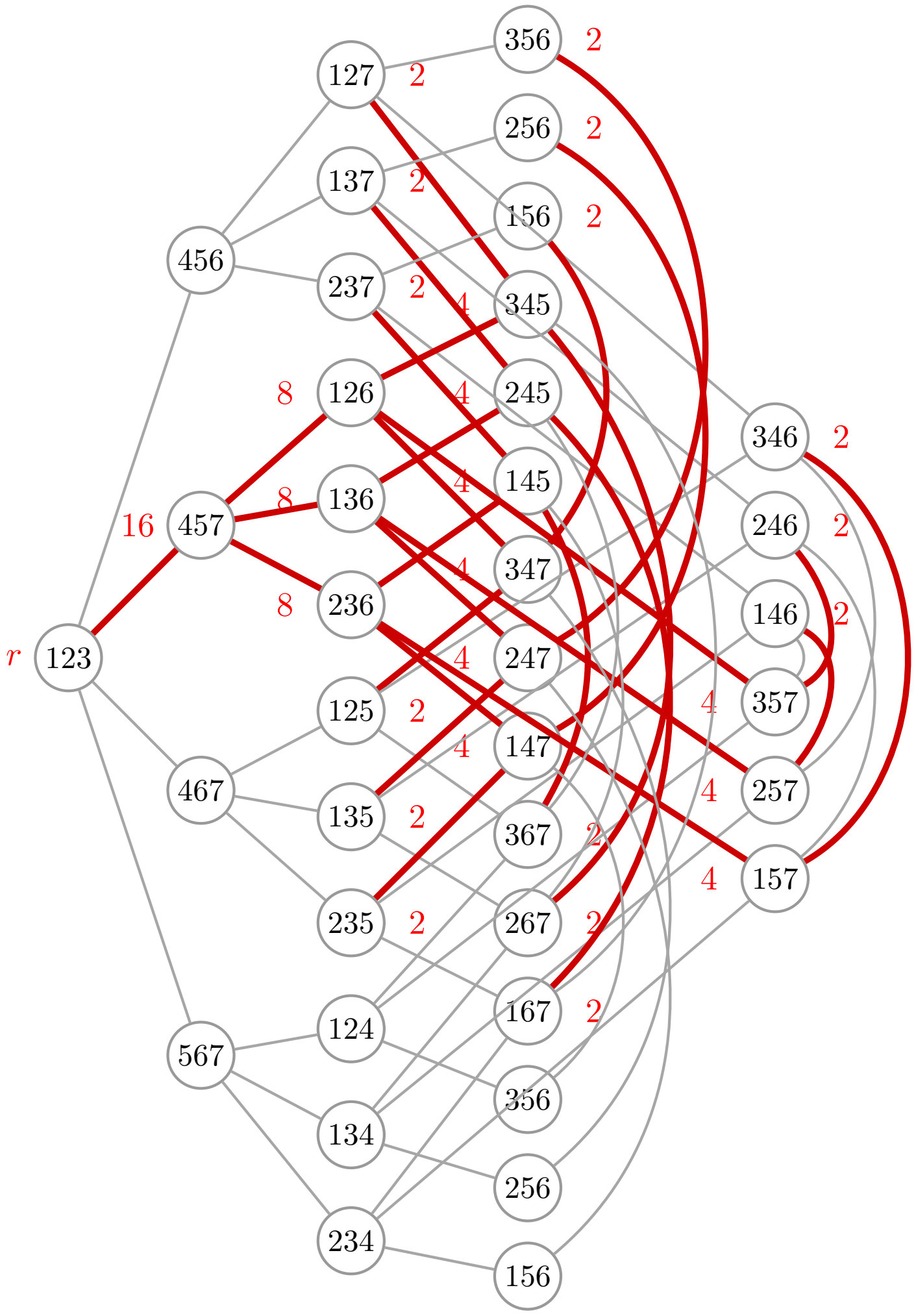

The graph of $K(7,3)$ is given in Figure~\ref{fig:combined_k73}, where a tree strategy that was used is indicated in red edges. In this representation, note that the vertices $\{3,5,6\},\{2,5,6\},\{1,5,6\}$ are drawn twice to make the representation easier. 

With respect to Figure \ref{fig:combined_k73}, define \textbf{2-weight groups} as follows. Group 1 contains the neighbours of the vertex $\{4,5,6\}$ other than the root; group 2 contains the neighbours of the vertex $\{4,6,7\}$ other than the root; group 3 contains the vertices $\{3,5,6\}, \{2,5,6\}, \{1,5,6\}$; group 4 contains the vertices $\{3,6,7\}, \{2,6,7\}, \{1,6,7\}$; and lastly group 5 contains the vertices $\{3,4,6\}, \{2,4,6\}, \{1,4,6\}$. The 2-weight groups defined here will be used in Section 5.

Adauto et al. recently showed the following results in \cite{Adauto}.

\begin{theorem}
\cite{Adauto}
For \( K(7, 3) \), we have 
\[
35 \leq \pi(K(7, 3)) \leq 36.
\]
\end{theorem}

\begin{theorem}
\cite{Adauto}
For \( K(9, 4) \), we have 
\[
126 \leq \pi(K(9, 4)) \leq 141.
\]
\end{theorem}

\begin{theorem}
\cite{Adauto}
For \( K(10, 4) \), we have 
\[
\pi(K(10, 4)) = 210; \quad \text{i.e.,} \quad K(10, 4) \text{ is Class 0}.
\]
\end{theorem}

Later, they showed:

\begin{theorem}
\cite{Adauto}
For any \( t \geq 3 \), let \( n = n(K(2t + 1, t)) \) and \( \alpha = \log_4\left( (5e)^{2/3} \right) \approx 1.25 \). Then, we have
\[
n \leq \pi(K(2t + 1, t)) \leq 0.045n^{\alpha} (\lg n)^{\alpha/2} < 0.045n^{1.26} (\lg n)^{0.63}.
\]
\end{theorem}

An \textbf{automorphism} of a graph is a bijective function from the vertex set of the graph to itself in a way that preserves the edge set. Automorphisms have been used for graph theoretic reserach before. In \cite{Pulaj}, the authors used automorphisms as they investigated Lemke graphs. Similarly, Adauto et al. use automorphisms in \cite{Adauto}.

In order to prove Theorem 3, the authors use symmetric $r$-strategies, each denoted $T$ and the collection of all these tree strategies is denoted $\mathcal{T}$ under the automorphisms of $T$. Without loss of generality, they select $\{1,2,3\}$ as the root, due the graph's vertex-transitive nature. They find that there are $3!\cdot 4!=144$ automorphisms of $T$, hence $|\mathcal{T}|=144$. All 144 strategies are identical in shape and the weights assigned to the vertices in one strategy are given in Figure~\ref{fig:combined_k73}; simply the vertices included in the tree varies. This way all of the vertices on the graph are weighted.

Then the authors take the average of the weights across 144 strategies for each vertex. This gives that all vertices at the same distance to the root have the same weight sum. This method is to take a conic combination of the strategies. A single tree strategy is valid by the Weight Function Lemma and the resulting conic combination is also valid by the Conic Lemma. They average the total weights of vertices at distance $d$ from the root, where $d\in\{1,2,3\}$, by dividing the sum of weights across the strategies to the number of vertices at each distance. This gives the coefficients 4, 3, 3 for the vertices at distance 1, 2, 3 to the root respectively. Here, $N_d(r)$ represents the collection of vertices that are at distance $d$ to the root.

Thus, the upper bound is computed as $\left\lfloor35.33\right\rfloor+1=36$:
\[3|C|\leq \sum_{v\in N_1(r)}4+\sum_{v\in N_2(r)}3+\sum_{v\in N_3(r)}3=106.\] And so, since $|C|\leq \left\lfloor\frac{106}{3}\right\rfloor=35$, it follows that $\pi(K(7,3))\leq35+1=36$.

For $K(9,4)$, a similar approach gives $4!\cdot 5!=2880$ automorphisms, and using the symmetry of the graph, they obtained the coefficients 16, 8, 8, 7 for the vertices at distances 1, 2, 3, 4 respectively. On $K(9,4)$, we have $|N_1(r)|=5, |N_2(r)|=20, |N_3(r)|=40,$ and $|N_4(r)|=60$. The calculation goes as follows:
\[7|C|\leq \sum_{v\in N_1(r)}16+\sum_{v\in N_2(r)}8+\sum_{v\in N_3(r)}8+\sum_{v\in N_4(r)}7\]
\[=5\cdot16+20\cdot8+40\cdot 8+60\cdot 7=980.\]
And so, since $|C|\leq \left\lfloor\frac{980}{7}\right\rfloor=140$, it follows that $\pi(K(9,4))\leq140+1=141$.
\section{Results}
\begin{figure}[h]
\centering
\begin{tikzpicture}[every node/.style={circle, draw, minimum size=9mm},
                    scale=0.7, transform shape]

\begin{scope}

\node (v1) at (5,2) {$123$};
\node (v2) at (5,0.5) {$457$};

\node (v3) at (2,-1) {$236$};
\node (v4) at (5,-1) {$136$};
\node (v5) at (8,-1) {$126$};

\node (v6) at (2,-3) {$145$};
\node (v7) at (0,-3) {$157$};
\node (v8) at (3.5,-3) {$147$};
\node (v9) at (5,-3) {$245$};
\node (v10) at (9,-3) {$347$};
\node (v11) at (7,-3) {$345$};

\node (v12) at (2,-6) {$367$};
\node (v13) at (0,-7) {$346$};
\node (v14) at (5,-5) {$356$};
\node (v15) at (9,-7) {$125$};

\node (v16) at (7,-6) {$127$};

\draw (v1)--(v2);
\draw (v2)--(v3);
\draw (v2)--(v4);
\draw (v2)--(v5);
\draw (v3)--(v6);
\draw (v3)--(v7);
\draw (v3)--(v8);
\draw (v4)--(v9);
\draw (v5)--(v10);
\draw (v5)--(v11);
\draw (v6)--(v12);
\draw (v7)--(v13);
\draw (v8)--(v14);
\draw (v9)--(v14);
\draw (v9)--(v12);
\draw (v10)--(v15);
\draw (v11)--(v16);
\draw (v12)--(v15);
\draw (v13)--(v15);
\draw (v13)--(v16);
\draw (v14)--(v16);

\end{scope}

\begin{scope}[xshift=11cm]

\node (v1) at (5,2) {$r$};
\node (v2) at (5,0.5) {$v_2$};

\node (v3) at (2,-1) {$v_3$};
\node (v4) at (5,-1) {$v_4$};
\node (v5) at (8,-1) {$v_5$};

\node (v6) at (2,-3) {$v_7$};
\node (v7) at (0,-3) {$v_6$};
\node (v8) at (3.5,-3) {$v_8$};
\node (v9) at (5,-3) {$v_9$};
\node (v10) at (9,-3) {$v_{11}$};
\node (v11) at (7,-3) {$v_{10}$};

\node (v12) at (2,-6) {$v_{13}$};
\node (v13) at (0,-7) {$v_{12}$};
\node (v14) at (5,-5) {$v_{14}$};
\node (v15) at (9,-7) {$v_{16}$};

\node (v16) at (7,-6) {$v_{15}$};

\draw (v1)--(v2);
\draw (v2)--(v3);
\draw (v2)--(v4);
\draw (v2)--(v5);
\draw (v3)--(v6);
\draw (v3)--(v7);
\draw (v3)--(v8);
\draw (v4)--(v9);
\draw (v5)--(v10);
\draw (v5)--(v11);
\draw (v6)--(v12);
\draw (v7)--(v13);
\draw (v8)--(v14);
\draw (v9)--(v14);
\draw (v9)--(v12);
\draw (v10)--(v15);
\draw (v11)--(v16);
\draw (v12)--(v15);
\draw (v13)--(v15);
\draw (v13)--(v16);
\draw (v14)--(v16);

\end{scope}

\end{tikzpicture}
\caption{Non-tree weight function structure for $K(7,3)$.}
\label{fig:wf1_updated}
\end{figure}
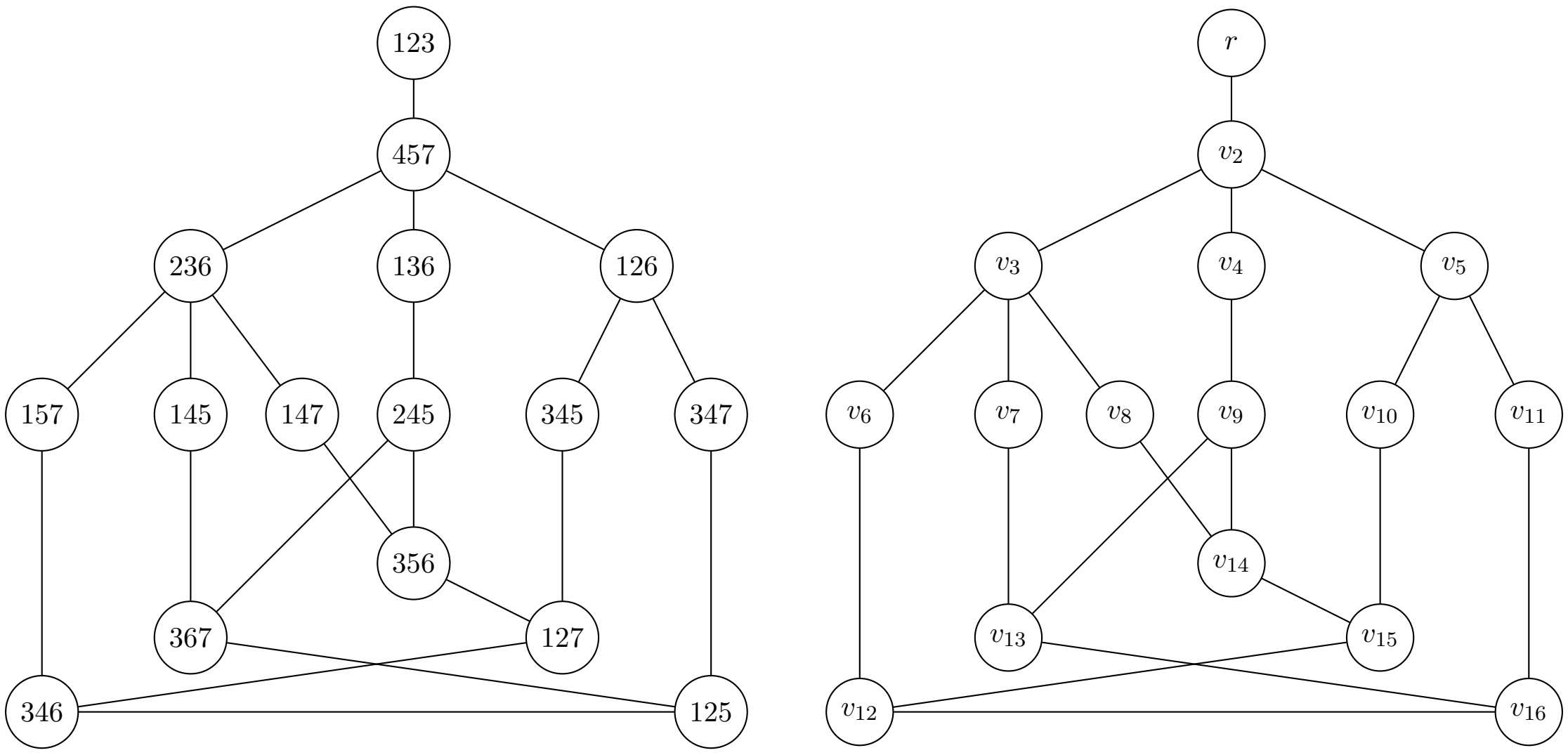

In order to decrease the upper bound for the pebbling number of $K(7,3)$ by one, which would prove that it is Class 0, we need to increase the coefficients of $N_2(r)$ and $N_3(r)$ simultaneously. These coefficients are the same on the previous method. If we increase only one, the total sum of the weights (the numerator) will increase, while the minimum coefficient (the denominator) will stay the same. This will cause the result of dividing the sum of the weights by the minimum coefficient to be greater, leading to a less tight upper bound. To construct new weight functions while preserving the symmetry method that the paper uses as well as improving two coefficients simultaneously is a challenge. The weight function we propose is given in Figure~\ref{fig:wf1_updated}.

The purpose of this structure is to include one vertex from every 2-weighted vertex group from the original tree structure in Figure~\ref{fig:combined_k73}, so that the coefficients increase in the same amount and preserve symmetry. Therefore, we included the vertices 346, 367, 356, 127, and 125 in the structure, and we define these vertices to be the peripheral vertices in the structure. The vertices at distance three to the root are selected to ensure that every peripheral vertex in the structure has a path to every vertex in distance two to the root that is at most length 4. This way, we ensure that a certain level of connectivity between the vertices of different distances in the structure exists.

In this structure, we assign $w(r)=0$ and the following weights to vertices:
\begin{equation}
\label{eq:weights}
w(v_i) =
\begin{cases}
16 & \text{if } i = 2,\\[6pt]
8  & \text{if } 3\leq i\leq 5,\\[6pt]
4 & \text{if } 6\leq i\leq 11,\\[6pt]
3.32  & \text{if } 12\leq i\leq 16.
\end{cases}
\end{equation}
The weights in this function are obtained by finding a maximal unsolvable pebbling configuration $C$ and solving the inequality $w(C)\leq w(J_r)$ where the weights of the peripheral vertices are set as an unknown variable $x$. Maximal configuration here means an unsolvable configuration such that adding a pebble to any vertex makes it solvable, though not guaranteed to give the unsolvable configuration with maximum possible number of pebbles. Then we solved the inequality to find the maximum value of $x$, which gave us the candidate value of approximately 3.32.

\begin{proposition}
     Let $G$ be the graph shown in Figure 1, $r$ be the root vertex, and $C$ be some configuration. If there exists two vertices $u$ and $v$ such that $C(u)\geq2^{d(u,r)-1}$ and $C(v)\geq2^{d(v,r)-1}$, then $C$ is $r$-solvable.
\end{proposition}
\begin{proof}
    Notice that all of the paths from any non-root vertex to the root must include the edge $rv_2$. In other words, the only channel from the non-root vertices to the root passes through the vertex $v_2$. Hence, we can move a pebble to the root if and only if we can move at least 2 pebbles to vertex $v_2$. The distance between any vertex to the vertex $v_2$ is one less than its distance to the root, $d(v,r)$. To guarantee that we will be able to move a pebble to $v_2$ from vertex $v$, we need at least $2^{d(v,r)-1}$ pebbles on vertex $v$. This way, regardless of the configuration of the other vertices, we can move a pebble to $v_2$ on a direct path. If we have at least two such vertices, we can move a pebble to $v_2$ from each, totaling the amount of pebbles at $v_2$ will be at least 2, guaranteeing that we can move a pebble to $r$.
\end{proof}

\begin{theorem}
Let $G$ be the graph shown in Figure 2, rooted at $r$, with weight function $w$ defined in~\eqref{eq:weights}. Then $(G,w)$ is valid.
\end{theorem}

\begin{proof}
Assume, for the sake of contradiction, that there exists an $r$-unsolvable
configuration $C$ such that $w(C) > w(J_r)$. Define the variables: 
\[x_1=C(v_2),\ x_2=\sum_{i=3}^{5}C(v_i),\ x_3=\sum_{i=6}^{11}C(v_i)\ \text{and}\ x_4=\sum_{i=12}^{16}C(v_i).\] 

Note that we have: \[w(J_r)=16+3\cdot8+6\cdot 4+5\cdot3.32=80.6.\] Since $w(C) > w(J_r)$, there must exists a vertex $v$ with $C(v)\geq2$.

First, suppose that $v \in \{v_2,\dots,v_{11}\}$ with $C(v) \ge 2$.
A pebbling move from $v$ to its parent $v'$ removes two pebbles from $v$ and adds
one pebble to $v'$. Since $w(v') = 2w(v)$, the change in weight is $w(v') - 2w(v) = 0$.
Thus, pebbling moves on vertices in $\{v_2,\dots,v_{11}\}$ preserve the total weight.

Because $G$ is finite and all such moves move pebbles closer to the root,
we may repeatedly apply these moves until no vertex in $\{v_2,\dots,v_{11}\}$
contains more than one pebble. Since $C$ is assumed to be unsolvable, this process
must end without placing a pebble on $r$, and the resulting configuration still
satisfies $w(C) > w(J_r)$.

Hence, we may assume that pebbling moves are possible only at vertices
$v_{12},\dots,v_{16}$, and that all vertices $v_2,\dots,v_{11}$ contain at most one
pebble.

Now consider a pebbling move from a vertex $v \in \{v_{12},\dots,v_{16}\}$ to its
parent. This move removes two pebbles of weight $3.32$ and adds one pebble of weight
$4$, so the total weight decreases by $6.64 - 4 = 2.64$.
Let $C'$ be the resulting configuration, so that, \[w(C') = w(C) - 2.64.\]

If $w(C') > w(J_r)$, then $C'$ satisfies the same assumptions as $C$, and we may
repeat the above argument. Therefore, the only remaining case is when,
\[
w(J_r) < w(C) \le w(J_r) + 2.64.
\]
Since $w(J_r) = 80.6$, this implies
\[
80.6 < w(C) \le 83.24.
\]

At this stage, all vertices $v_2,\dots,v_{11}$ contain at most one pebble, and the
remaining pebbles lie on vertices $v_{12},\dots,v_{16}$. Now, define the vertex levels as $V$-sets as follows:
\[V_1=\{v_2\},\quad V_2=\{v_3,v_4,v_5\},\quad V_3=\{v_6,v_7,v_8,v_9,v_{10},v_{11}\},\quad V_4=\{v_{12},v_{13},v_{14}, v_{15}, v_{16}\}.\]

\begin{table}[]

\begin{minipage}{0.48\textwidth}
\centering
\textbf{Cases with $x_1 = 0$} \\
\medskip
\renewcommand{\arraystretch}{1.1}
\begin{tabular}{cccc|c}
\hline
$x_1$ & $x_2$ & $x_3$ & $x_4$ & Total Weight \\
\hline
0 & 0 & 0 & 25 & 83.00 \\
0 & 0 & 2 & 22 & 81.04 \\
0 & 0 & 3 & 21 & 81.72 \\
0 & 0 & 4 & 20 & 82.40 \\
0 & 0 & 5 & 19 & 83.08 \\
0 & 1 & 0 & 22 & 81.04 \\
0 & 1 & 1 & 21 & 81.72 \\
0 & 1 & 2 & 20 & 82.40 \\
0 & 1 & 3 & 19 & 83.08 \\
0 & 1 & 5 & 16 & 81.12 \\
0 & 1 & 6 & 15 & 81.80 \\
0 & 2 & 0 & 20 & 82.40 \\
0 & 2 & 1 & 19 & 83.08 \\
0 & 2 & 3 & 16 & 81.12 \\
0 & 2 & 4 & 15 & 81.80 \\
0 & 2 & 5 & 14 & 82.48 \\
0 & 2 & 6 & 13 & 83.16 \\
0 & 3 & 1 & 16 & 81.12 \\
0 & 3 & 2 & 15 & 81.80 \\
0 & 3 & 3 & 14 & 82.48 \\
0 & 3 & 4 & 13 & 83.16 \\
0 & 3 & 6 & 10 & 81.20 \\
\hline
\end{tabular}
\end{minipage}
\hfill
\begin{minipage}{0.48\textwidth}
\centering
\textbf{Cases with $x_1 = 1$} \\
\medskip
\renewcommand{\arraystretch}{1.1}
\begin{tabular}{cccc|c}
\hline
$x_1$ & $x_2$ & $x_3$ & $x_4$ & Total Weight \\
\hline
1 & 0 & 0 & 20 & 82.40 \\
1 & 0 & 1 & 19 & 83.08 \\
1 & 0 & 3 & 16 & 81.12 \\
1 & 0 & 4 & 15 & 81.80 \\
1 & 0 & 5 & 14 & 82.48 \\
1 & 0 & 6 & 13 & 83.16 \\
1 & 1 & 1 & 16 & 81.12 \\
1 & 1 & 2 & 15 & 81.80 \\
1 & 1 & 3 & 14 & 82.48 \\
1 & 1 & 4 & 13 & 83.16 \\
1 & 1 & 6 & 10 & 81.20 \\
1 & 2 & 0 & 15 & 81.80 \\
1 & 2 & 1 & 14 & 82.48 \\
1 & 2 & 2 & 13 & 83.16 \\
1 & 2 & 4 & 10 & 81.20 \\
1 & 2 & 5 & 9  & 81.88 \\
1 & 2 & 6 & 8  & 82.56 \\
1 & 3 & 0 & 13 & 83.16 \\
1 & 3 & 2 & 10 & 81.20 \\
1 & 3 & 3 & 9  & 81.88 \\
1 & 3 & 4 & 8  & 82.56 \\
1 & 3 & 5 & 7  & 83.24 \\
\hline
\end{tabular}
\end{minipage}
\centering
\caption{Distributions of pebbles satisfying $80.6 \le w(C) \le 83.24$.}
\label{tab:pebbling_cases}

\end{table}

The Python code in Appendix A1 gives the pebble distributions in Table 1. These results are bound by the following constraints:
\begin{itemize}
    \item Our main constraint is $80.6 < 16x_1 + 8x_2 + 4x_3 + 3.32x_4 \le 83.24$, and for each distribution, the result is given in the column labeled \textit{Total}.
    \item Given that all vertices in sets $V_1,V_2,V_3$ can have at most one pebble each, we have,\\
    \[x_1\leq1,\ x_2\leq3,\ x_3\leq 6.\]
\end{itemize}
Now, we will divide the configurations into two cases where in one case $x_1=0$ and in the second, $x_1=1$. We will show that in both cases, all configurations are solvable, hence showing that the weight function strategy is valid.
\par
\textbf{CASE 1 ($x_1=1$):} Firstly, we will show that all cases where $x_1=1$ lead to solvable configurations. The code given in the Appendix A2 checks for the following claim:

\textbf{Claim 1:} For any initial configuration derived from one of the $V$-sets distributions where $x_1=1$, we can force one of the following through a series of pebbling steps:

There exists a vertex in $V_4$ with at least 8 pebbles, a vertex in $V_3$ with at least 4 pebbles, and a vertex in $V_2$ with at least 2 pebbles.

The code in Appendix A2 checks for all potential configurations we can derive from the x-group distributions with $x_1=1$, and tries to find a counterexample to Claim 1. It outputs the result that Claim 1 is correct by confirming no counterexamples exist. Note that in any of these cases, we can apply Proposition 1 and conclude that all of the configurations where $x_1=1$ are solvable.

\textbf{CASE 2 ($x_1=0$):} We now turn to the $V$-set distributions with $x_1=0$. These cases are more difficult to check all at once, so we will run the code from Appendix A3 for each case one by one.

The code in Appendix A3 checks for the following claim:

\textbf{Claim 2:} For any initial configuration derived from one of the $V$-set distributions where $x_1=0$, we can force one of the following through a series of pebbling steps:
\begin{itemize}
    \item There exists a vertex in $V_4$ with at least 16 pebbles, a vertex in $V_3$ with at least 8 pebbles, or a vertex in $V_2$ with at least 4 pebbles.
    \item There exists two vertices in $V_4$ with each at least 8 pebbles, two vertices in $V_3$ with each at least 4 pebbles, or two vertices in $V_2$ with each at least 2 pebbles.
    \item There exists a vertex in $V_4$ with each at least 8 pebbles and a vertex in $V_3$ with at least 4 pebbles, a vertex in $V_4$ with each at least 8 pebbles and a vertex in $V_2$ with at least 2 pebbles, or a vertex in $V_3$ with each at least 4 pebbles and a vertex in $V_2$ with at least 2 pebbles.
\end{itemize}
Here, the first three conditions allow us to move a pebble to the root directly based on the distance to the root of the vertices. The remaining conditions satisfy Proposition 1 and show that the configuration is solvable.

The code in Appendix A3 checks for all potential configurations we can derive from the $V$-set distributions with $x_1=0$, and tries to find a counterexample to Claim 2. It outputs the result that Claim 2 is correct by confirming no counterexamples exist.

Therefore, this shows that any configuration such that $x_1=0$ is solvable. Then, there is no unsolvable configuration $C$ as we assumed. This is a contradiction. Therefore, Theorem 7 holds.

\end{proof}

\begin{theorem}
    $K(7,3)$ is Class 0.
\end{theorem}

\begin{proof}
    Let $w(i)$ be the weight function defined by (1) on the subgraph $G$ of $K(7,3)$ shown in Figure 2. By Theorem 7, $(G,w)$ is a valid strategy. 

    Note that every vertex used the tree weight function structure $T$ given in Figure 1 used by Adauto et al. \cite{Adauto} should appear in our structure. We then use tree strategy to attach the remaining vertices that appear in the strategy used by Adauto et al. but are not in $G$ (in other words, all vertices in $V(T)\setminus V(G)$). For instance, the vertices $\{2,4,7\}$ and $\{1,3,5\}$ appear in $T$ but are not in $G$. Then, we add these vertices and the edges $\{1,3,6\}\{2,4,7\}$ and $\{2,4,7\}\{1,3,5\}$ and assign $\{2,4,7\}$ and $\{1,3,5\}$ the weights 4 and 2 respectively. Since we showed in the proof of Lemma 1 that such weight distribution does not change the total weight of the configuration after the pebbling moves, we can add all vertices from the original tree strategy to $G$ in this manner.

    In graph $G$, every vertex in ${v_{12}, ...,v_{16}}$ is selected from a 2-weight group from the original tree structure. Since $K(7,3)$ is vertex-transitive, we obtain three structures where the vertices in ${v_{12}, ...,v_{16}}$ switch with the three vertices in their respective 2-weight groups. In other words, every vertex in $\{v_{12}, ...,v_{16}\}$ gets weighted 3.32 in one of the three structures, and weighted 2 in the other two structures. We take a conic combination of these three structures, and because we showed each of them are valid weight functions, the result is also a valid weight function by the Conic Lemma. This gives us that every vertex that was weighted 2 in the original tree strategy is now weighted 2.44, which is obtained from the conic combination of the weights of these three structures:
\[\frac{3.32+2+2}{3}=2.44.\]
Hence, instead of 3, the new coefficients for vertices in $N_2(r)$ and $N_3(r)$ becomes
\[\frac{2\cdot2.44+8}{4}=\frac{12.88}{4}=3.22.\]
We recalculate the upper bound by replacing the coefficients of 3 with 3.22 in the following inequality:
\[3|C|\leq \sum_{v\in N_1(r)}4+\sum_{v\in N_2(r)}3.22+\sum_{v\in N_3(r)}3.22=4\cdot4+3.22\cdot12+3.22\cdot 18=112.6.\]

Then, the upper bound is calculated as $\left\lfloor\frac{112.6}{3.22}\right\rfloor+1=\left\lfloor34.97\right\rfloor+1=34+1=35$.
This result improves the previous upper bound of 36, providing the exact pebbling number for $K(7,3)$ as 35. Hence, we have shown that $K(7,3)$ is Class 0.
\end{proof}
Now that we proved Theorem 8, we turn to $K(9,4)$. To improve the upper bound of $\pi(K(9,4))$, we propose the following structure:

\begin{figure}[h]
\centering
\begin{tikzpicture}[every node/.style={circle, draw, minimum size=9mm},
                    scale=0.8, transform shape]

\node (v1) at (5,2) {$v_1$};
\node (v2) at (5,0.5) {$v_2$};

\node (v3) at (0,-1) {$v_3$};
\node (v4) at (2,-1) {$v_4$};
\node (v5) at (8,-1) {$v_5$};
\node (v6) at (10,-1) {$v_6$};

\node (v7) at (-2,-3) {$v_7$};
\node (v8) at (0,-3) {$v_8$};
\node (v9) at (2,-3) {$v_9$};
\node (v10) at (4,-3) {$v_{10}$};
\node (v11) at (6,-3) {$v_{11}$};
\node (v12) at (8,-3) {$v_{12}$};
\node (v13) at (10,-3) {$v_{13}$};
\node (v14) at (12,-3) {$v_{14}$};

\node (v15) at (-2,-5) {$v_{15}$};
\node (v16) at (0,-5) {$v_{16}$};
\node (v17) at (2,-5) {$v_{17}$};
\node (v18) at (4,-5) {$v_{18}$};
\node (v19) at (6,-5) {$v_{15}$};
\node (v20) at (8,-5) {$v_{16}$};
\node (v21) at (10,-5) {$v_{17}$};
\node (v22) at (12,-5) {$v_{18}$};

\node (v23) at (2,-7) {$v_{19}$};
\node (v24) at (8,-7) {$v_{20}$};

\draw (v1)--(v2);
\draw (v2)--(v3);
\draw (v2)--(v4);
\draw (v2)--(v5);
\draw (v2)--(v6);

\draw (v3)--(v7);
\draw (v3)--(v9);
\draw (v4)--(v8);
\draw (v4)--(v10);

\draw (v5)--(v11);
\draw (v5)--(v13);
\draw (v6)--(v12);
\draw (v6)--(v14);

\draw (v15)--(v7);
\draw (v17)--(v9);
\draw (v16)--(v8);
\draw (v18)--(v10);

\draw (v19)--(v11);
\draw (v21)--(v13);
\draw (v20)--(v12);
\draw (v22)--(v14);

\draw (v15)--(v23);
\draw (v17)--(v24);
\draw (v16)--(v23);
\draw (v18)--(v24);

\draw (v19)--(v23);
\draw (v21)--(v24);
\draw (v20)--(v23);
\draw (v22)--(v24);

\end{tikzpicture}
\caption{Non-tree weight function structure for $K(9,4)$.}
\label{fig:wf2_updated}
\end{figure}
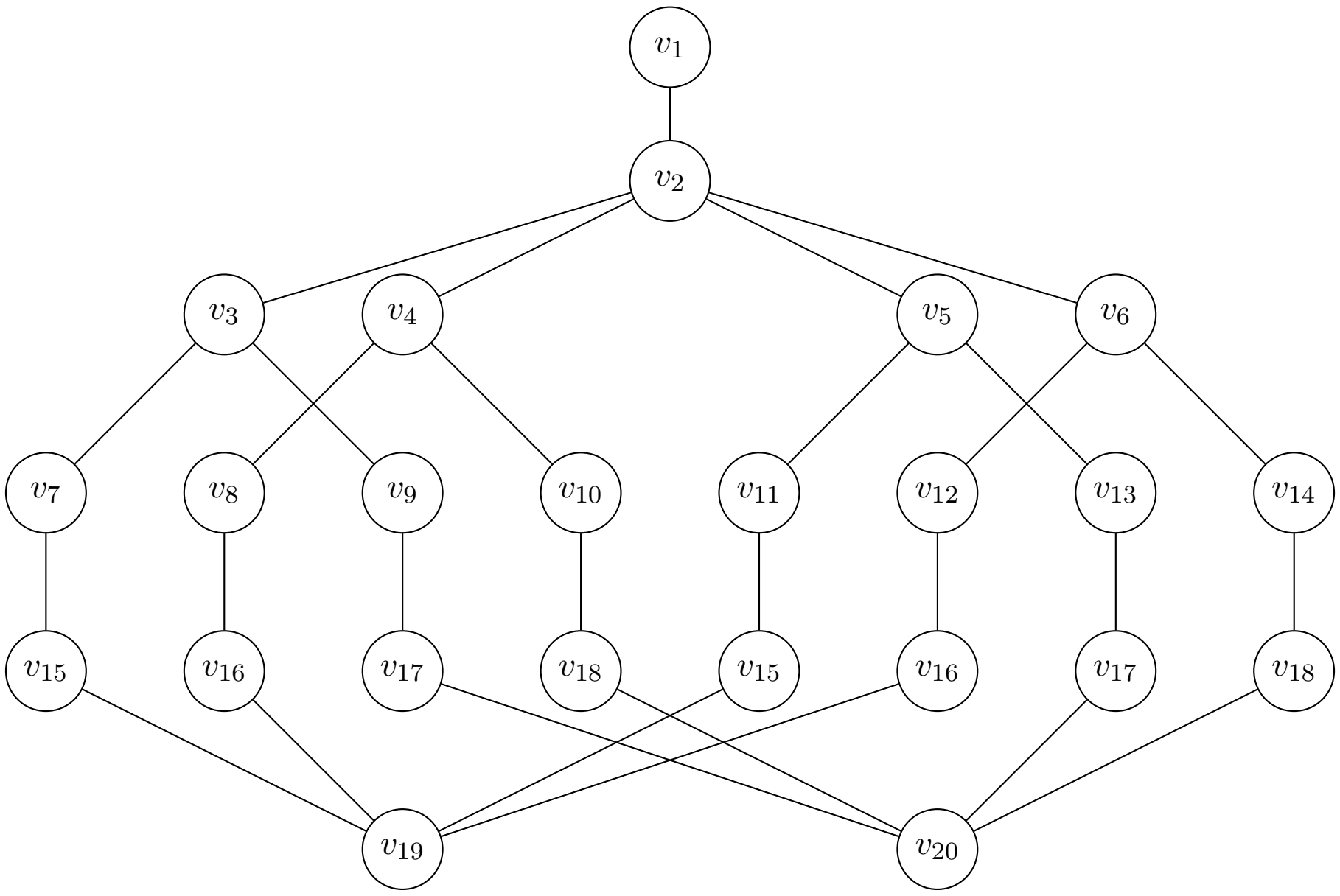
The associated weight function is given as follows:
\begin{equation}
\label{eq:w2}
w_2(v_i) =
\begin{cases}
80 & \text{if } i = 2,\\[6pt]
40  & \text{if } 3\leq i\leq 6,\\[6pt]
20 & \text{if } 7\leq i\leq 14,\\[6pt]
10  & \text{if } 15\leq i\leq 18,\\[6pt]
8  & \text{if } i=19, 20,\\[6pt]
0  & \text{if } i = 1.
\end{cases}
\end{equation}
\newpage
\begin{theorem}
Let $G$ be the graph defined in Figure 3, rooted at $r=v_1$, with weight function $w_2$ given in~\eqref{eq:w2}.
Then $(G,w_2)$ is valid.
\end{theorem}
\begin{proof}
    Assume, for the sake of contradiction, that there exists an $r$-unsolvable
configuration $C$ such that $w(C) > w(J_r)$. Define the variables: 
\[x_1=C(v_2), x_2=\sum_{i=3}^{6}C(v_i), x_3=\sum_{i=7}^{14}C(v_i), x_4=\sum_{i=15}^{18}C(v_i),\ \text{and}\ x_5=\sum_{i=19}^{20}C(v_i).\]

Note that we have $w(J_r)=80+4\cdot40+8\cdot 20+8\cdot10+2\cdot 8=496.$ Since $w(C) > w(J_r)$, there must exists a vertex $v$ with $C(v)\geq2$.

First, suppose that $v \in \{v_2,\dots,v_{22}\}$ with $C(v) \ge 2$.
A pebbling move from $v$ to its parent $v'$ removes two pebbles from $v$ and adds
one pebble to $v'$. Since $w(v') = 2w(v)$, the change in weight is
$\Delta w = w(v') - 2w(v) = 0.$ Thus, pebbling moves on vertices $\{v_2,\dots,v_{22}\}$ preserve the total weight.

Because $G$ is finite and all such moves move pebbles closer to the root,
we may repeatedly apply these moves until no vertex in $\{v_2,\dots,v_{22}\}$
contains more than one pebble. Since $C$ is assumed to be unsolvable, this process
must end without placing a pebble on $r$, and the resulting configuration still
satisfies $w(C) > w(J_r)$. Hence, we may assume that pebbling moves are possible only at vertices
$v_{23},v_{24}$, and that all vertices $v_2,\dots,v_{22}$ contain at most one
pebble.

Now consider a pebbling move from a vertex $v \in \{v_{23},v_{24}\}$ to its
parent. This move removes two pebbles of weight $8$ and adds one pebble of weight
$10$, so the total weight decreases by $6$.
Let $C'$ be the resulting configuration, so that, \[w(C') = w(C) - 6.\]

If $w(C') > w(J_r)$, then $C'$ satisfies the same assumptions as $C$, and we may
repeat the above argument. Therefore, the only remaining case is when,
$w(J_r) < w(C) \le w(J_r) + 6$.
This implies
$496 < w(C) \le 502$.

Now, define the vertex levels as $V$-sets as follows:
\[V_1=\{v_2\}, \quad V_2=\{v_3,v_4,v_5, v_6\}, \quad V_3=\{v_7,...,v_{14}\}, \quad V_4=\{v_{15},..., v_{18}\}, \quad V_5=\{v_{19}, v_{20}\}.\]

The Python code in Appendix A4 gives the 362 $V$-sets pebbling tuples that satisfy the lower and upper bounds of 496 and 502. We use the code in Appendix A5 to check the configurations where $C(v_2)=1$, and the code in Appendix A6 to check the configurations where $C(v_2)=0$. These algorithms are the analogues of the codes we used in the proof of Theorem 7, adjusted for the distance of the each $V$-set to the root in the new structure. The code confirms that all configurations we check are solvable by checking that they satisfy the success states (these states can be found in the code). This is a contradiction since we assumed there exists an unsolvable configuration. Therefore, this strategy is valid.
\end{proof}

As we proved the validity of our weight function strategy, we can use it to improve the upper bound of the Kneser graph $K(9,4)$.

\begin{theorem}
    For $K(9,4)$, we have
    \[126\leq \pi(K(9,4))\leq139.\]
\end{theorem}

\begin{proof}
    Let $w_2(i)$ be the weight function defined in (2) on the graph $G$ shown in Figure 3. By Theorem 9, $(G,w_2)$ satisfies the Weight Function Lemma. 

    Note that every vertex used in the structure $G$ appears in the tree weight functions structure used by Adauto et al. \cite{Adauto}. We then use the tree strategy of the original method to attach the remaining vertices that appear in the strategy used by Adauto et al. but are not in $G$. Since we showed in the proof of Lemma 1 that such a weight distribution does not change the total weight of the configuration after the pebbling moves, we are allowed to add all vertices from the original tree strategy to $G$ in this manner.

    We calculate the resulting peripheral weights by taking a conic combination of 18 strategies. In $G$, we use only two peripheral vertices, namely $v_{23}$ and $v_{24}$. There are 36 peripheral vertices in the original tree strategy. So we use 36 strategies to improve the weight of every peripheral vertex twice. This is the same as taking the average over the peripheral vertices in one strategy. Thus, we get the new weights as follows:
    \[\frac{34\cdot 5+2\cdot 8}{36}=\frac{186}{36}=5.1667.\]

    Thus, we manage to improve the peripheral weights from the previous 5 to 5.1667. We replace the old weight with the new weight in the calculation to the get the following last coefficient:
    \[\frac{24\cdot 10+36\cdot 5.1667}{60}=\frac{426}{60}=7.1.\]
    Here, we repeat their calculation by replacing their last coefficient 7 with 7.1. Then, we obtain,
    \[\frac{5\cdot 16+20\cdot 8+40\cdot 8+60\cdot 7.1}{7.1}=\frac{986}{7.1}=138.873.\]
    The floor of this result is 138; when we add 1, we obtain the upper bound on $\pi(K(9,4))$ as 139.

\end{proof}

\begin{table}[h!]
\centering
\begin{tabular}{@{}r r r r@{}}
\toprule
\textbf{$t$-value} & \textbf{Exact Bound  (Code)} & \textbf{General Bound (Thm 7)} & \textbf{Difference} \\ \midrule
3  & 36                      & 10                       & -26                   \\
4  & 141                     & 65                       & -76                   \\
5  & 610                     & 390                      & -220                  \\
6  & 2,417                   & 2,286                    & -131                  \\
7  & 9,760                   & 13,304                   & 3,544               \\
8  & 43,558                  & 77,055                   & 33,497              \\
9  & 180,126                 & 444,829                  & 264,703             \\
10 & 804,024                 & 2,561,795                & 1,757,771           \\
11 & 3,374,611               & 14,727,046               & 11,352,435          \\
12 & 15,066,929              & 84,544,479               & 69,477,550          \\
13 & 63,886,907              & 484,819,882              & 420,932,975         \\
14 & 285,329,545             & 2,777,758,441            & 2,492,428,896       \\
15 & 1,218,942,475           & 15,903,676,095           & 14,684,733,620      \\
16 & 5,445,826,700           & 91,000,397,898           & 85,554,571,198      \\
17 & 23,398,858,142          & 520,443,616,471          & 497,044,758,329     \\
18 & 104,574,175,382         & 2,975,239,177,881        & 2,870,665,002,499   \\
19 & 451,374,895,742         & 17,002,567,635,050       & 16,551,192,739,308  \\
20 & 2,017,970,122,788       & 97,134,428,941,096       & 95,116,458,818,308  \\ \bottomrule
\end{tabular}
\caption{Comparison of Pebbling Bounds for $t \in \{3, \dots, 20\}.$}
\label{tab:pebbling_bounds}
\end{table}

 Now, we will look into Theorem 6. Based on the proof of this theorem in \cite{Adauto}, we implemented a program such that when we enter the $t$ value, it outputs the pebbling bound obtained by generalized tree structures \cite{Adauto} used to establish Theorem 6. Based on this code, given in Appendix A7, we created a table that compares the bound found by Theorem 6, the exact bound found by the code, and their difference. These data is given in Table~\ref{tab:pebbling_bounds} for $t$ values between 3 and 20.

On this table, we can see that the bound given by Theorem 6 gives smaller bound than the bound obtained from the tree strategies for $t$ in $\{3,4,5,6\}$. On the other hand, for all $t\geq 7$, the bound from Theorem 6 gives a significantly larger value. The difference seems to increase exponentially for this data set. 

This suggests that the bound given by Theorem 6 is not tight and the $\alpha$ value in the bound can be improved.
    
\section{Future Research}
We proved that the smallest open case for the question of whether Kneser graphs of the form $K(2t+1,t)$ are Class 0, which is when $t=3$, is indeed Class 0. Additionally, we improved the upper bound of $K(9,4)$ from 141 to 139. These results support the conjecture and provide more evidence that the Class 0 property holds for all graphs of the form $K(2t+1, t)$. However, it is still possible that there is a counterexample, so further investigation is needed. 

Another important take-away from this paper would be that to find bounds for pebbling numbers of graphs, instead of starting from a generalized valid strategy and obtaining the bound as such, we can custom construct a strategy based on what helps us to improve the bound on a specific graph. In other words, it gives us the sense that if we manage to decompose the graphs in an effective way and come up with an easier method to prove validity of the strategies, we can obtain much tighter bounds with respect to the bounds from tree strategies. 

In the light of this, it might be a worthwhile future project to construct an algorithm that will automate the validity check for any structure of manageable size. This would allow the researcher to come up with a substructure for a graph based on intuition and leave it to the algorithm to check if it is indeed valid.

Another direction to explore would be improving the general bound for all Kneser graphs of the form $K(2t+1,t)$. As we mentioned, the general bound is significantly larger than the exact bound given by the tree structure. It would be meaningful contribution to be able to model the difference growth as a function of $t$ and tighten the general bound accordingly to obtain an asymptotic upper bound that gives more accurate results.

We then propose the following conjecture:

\begin{conjecture}
    For any  $t \geq 55$ and for $n = n(K(2t + 1, t))$, we have
\[
n \leq \pi(K(2t + 1, t)) \leq 0.045n^{1.09} (\lg n)^{1.09/2} = 0.045n^{1.09} (\lg n)^{0.545}.
\]
\end{conjecture}

This conjecture improves the $\alpha$ in Theorem 6 from approximately 1.25 to 1.09, and we derived this conjecture through computational methods. We examined the difference between the bound given by our conjecture and bound obtained from the generalized tree strategy calculated through the code we wrote (Appendix A7) based on the Adauto et al.'s proof of Theorem 6 in \cite{Adauto}. Through midpoint method, we found that the conjectured bound is an accurate upper bound for all $t\geq 55$. More specifically, we first calculated the value of conjectured bound minus the exact bound (from the code) for $t=200$ and found that the value is positive. This meant that the conjectured bound was larger than the bound given by the tree strategy for $t=200$, and since we know that the latter is a proven upper bound, this means the conjectured upper bound is a correct (though not tight) upper bound. 

Then, we found the smallest value of $t$ for which the conjecture holds by checking $t=100$, then $t=50$, then $t=75$ and so on based on the sign of the difference at each step. This way, we found that the difference is negative when $t=54$ and positive when $t=55$. The observed difference between the two bounds appears to grow exponentially after $t=55$. This provides strong evidence that the conjectured bound is valid for all $t\geq 55$ as the difference will never be negative for any $t\geq 55$. However, this observation is based on finite computational data and does not constitute a proof, hence we leave the improvement on Theorem 6 as a conjecture.
\newline

\noindent Note: During the preparation of this work, the author(s) used AI tools to assist with the Tikz diagrams. The authors reviewed and edited the output as needed and take full responsibility for the content of the published article.

\newpage

\appendix
\section{Appendix}

\begin{multicols}{2} 

\subsection*{A1}
\label{app:A1}
This code outputs the $V$-set distributions used for Theorem 8.
\begin{lstlisting}
solutions_x1_0 = []
solutions_x1_1 = []

#### Bounds ####
lower = 80.6
upper = 83.24

#### Bound Each x-group and Calculate Amount in x4 ####
for x1 in range(0, 2):
    for x2 in range(0, 4):
        for x3 in range(0, 7):
            base = 16*x1 + 8*x2 + 4*x3
            remaining_min = lower - base
            remaining_max = upper - base
            if remaining_max < 0:
                continue
            x4_min = max(0, int(remaining_min // 3.32))
            x4_max = int(remaining_max // 3.32) + 1
            for x4 in range(x4_min, x4_max + 1):
                value = base + 3.32*x4
                if lower < value <= upper:
                    row = (x1, x2, x3, x4, round(value, 2))
                    if x1 == 0:
                        solutions_x1_0.append(row)
                    else:
                        solutions_x1_1.append(row)

#### Create Tuple Table ####
def print_table(title, data):
    print(title)
    print("-" * len(title))
    print(f"{'x1':>3} {'x2':>3} {'x3':>3} {'x4':>4} {'value':>7}")
    for row in data:
        print(f"{row[0]:>3} {row[1]:>3} {row[2]:>3} {row[3]:>4} {row[4]:>7}")
    print(f"Total: {len(data)}")
print_table("Solutions with x1 = 0", solutions_x1_0)
print_table("Solutions with x1 = 1", solutions_x1_1)
\end{lstlisting}
\newpage
\subsection*{A2}
\label{app:A2}
This code checks the solvability of the configurations for Theorem 8 Case 1.
\begin{lstlisting}
from collections import defaultdict, deque
from itertools import product

###### Graph ######
edges = [(1, 2), (2, 3), (2, 4), (2, 5), (3, 6), (3, 7), (3, 8), (4, 9), (5, 10), (5, 11), 
    (6, 12), (7, 13), (8, 14), (9, 13), (9, 14), (10, 15), (11, 16), (12, 15), (12, 16), 
    (13, 16), (14, 15)]
graph = defaultdict(list)
for u, v in edges:
    graph[u-1].append(v-1)
    graph[v-1].append(u-1)
graph = dict(graph)

###### X-Groups ######
X1 = [1]  
X2 = [2, 3, 4]
X3 = [5, 6, 7, 8, 9, 10]
X4 = [11, 12, 13, 14, 15]


##### At most 1 Pebble Restriction ######
def binary_distribute(vertices, total):
    for bits in product([0, 1], repeat=len(vertices)):
        if sum(bits) == total:
            yield {vertices[i]: bits[i] for i in range(len(vertices))}

###### Unrestricted distribution for X4 #####
def distribute(total, vertices):
    if len(vertices) == 1:
        yield {vertices[0]: total}
        return
    v = vertices[0]
    for i in range(total + 1):
        for rest in distribute(total - i, vertices[1:]):
            d = {v: i}
            d.update(rest)
            yield d

###### Success States ######
def is_success(c):
    for v in X4:
        if c[v] >= 8:
            return True
    for v in X3:
        if c[v] >= 4:
            return True
    for v in X2:
        if c[v] >= 2:
            return True
    return False

#### Pebbling Move Def ######
def neighbours(c):
    for u in range(16):
        if c[u] >= 2:
            for v in graph[u]:
                new = list(c)
                new[u] -= 2
                new[v] += 1
                yield tuple(new)

###### Reachability search BFS ########
def can_force_success(start, max_states=200_000):
    seen = set()
    Q = deque([start])
    while Q:
        c = Q.popleft()
        if c in seen:
            continue
        seen.add(c)
        if is_success(c):
            return True
        if len(seen) > max_states:
            return False
        for nxt in neighbours(c):
            if nxt not in seen:
                Q.append(nxt)
    return False

###### Check Tuple ######
def check_tuple(x2, x3, x4):
    base = [0]*16
    base[1] = 1  
    for d2 in binary_distribute(X2, x2):
        for d3 in binary_distribute(X3, x3):
            for d4 in distribute(x4, X4):
                c = base[:]
                for d in (d2, d3, d4):
                    for v, k in d.items():
                        c[v] += k
                start = tuple(c)
                if not can_force_success(start):
                    print("COUNTEREXAMPLE FOUND:")
                    print(start)
                    return False
    return True

###### The Tuple to Check ######
x_tuples = []

###### The loop ######
for (x2, x3, x4) in x_tuples():
    print(f"Checking x2={x2}, x3={x3}, x4={x4}")
    if not check_tuple(x2, x3, x4):
        break
\end{lstlisting}
\newpage
\subsection*{A3}
\label{app:A3}
This code checks the solvability of the configurations for Theorem 8 Case 2.
\begin{lstlisting}
from collections import defaultdict, deque
from itertools import product

###### Graph  ######
edges = [(1, 2), (2, 3), (2, 4), (2, 5), (3, 6), (3, 7), (3, 8),
    (4, 9), (5, 10), (5, 11), (6, 12),(7, 13),(8, 14),(9, 13), 
    (9, 14),(10, 15),   (11, 16),(12, 15),(12, 16), (13, 16),(14, 15)]

graph = defaultdict(list)
for u, v in edges:
    graph[u-1].append(v-1)
    graph[v-1].append(u-1)
graph = dict(graph)

#### X-Groups #######
X1 = [1]        
X2 = [2, 3, 4]
X3 = [5, 6, 7, 8, 9, 10]
X4 = [11, 12, 13, 14, 15]

#### Success States ######
def is_success(cfg):
    if any(cfg[v] >= 16 for v in X4):
        return True
    if any(cfg[v] >= 8 for v in X3):
        return True
    if any(cfg[v] >= 4 for v in X2):
        return True
    if any(cfg[v] >= 8 for v in X4) and any(cfg[v] >= 4 for v in X3):
        return True
    if any(cfg[v] >= 8 for v in X4) and any(cfg[v] >= 2 for v in X2):
        return True
    if any(cfg[v] >= 4 for v in X3) and any(cfg[v] >= 2 for v in X2):
        return True
    if sum(1 for v in X4 if cfg[v] >= 8) >= 2:
        return True
    if sum(1 for v in X3 if cfg[v] >= 4) >= 2:
        return True
    if sum(1 for v in X2 if cfg[v] >= 2) >= 2:
        return True
    return False

##### Pebbling Step ######
def neighbours(cfg):
    for u in range(16):
        if cfg[u] >= 2:
            for v in graph[u]:
                new = list(cfg)
                new[u] -= 2
                new[v] += 1
                yield tuple(new)

###### Reachability search BFS #######
def can_force_success(start, max_states=200_000):
    seen = set()
    Q = deque([start])
    while Q:
        c = Q.popleft()
        if c in seen:
            continue
        seen.add(c)
        if is_success(c):
            return True
        if len(seen) > max_states:
            return False
        for nxt in neighbours(c):
            if nxt not in seen:
                Q.append(nxt)
    return False

##### Distribute pebbles ######
def binary_distribute(vertices, total):
    for bits in product([0,1], repeat=len(vertices)):
        if sum(bits) == total:
            yield {vertices[i]: bits[i] for i in range(len(vertices))}
def distribute(vertices, total):
    if len(vertices) == 1:
        yield {vertices[0]: total}
        return
    v = vertices[0]
    for i in range(total + 1):
        for rest in distribute(vertices[1:], total - i):
            d = {v: i}
            d.update(rest)
            yield d

###### Tuples to Check ######
x_tuples = []

###### Loop ######
for x1, x2, x3, x4 in x_tuples:
    print(f"Checking tuple x1={x1}, x2={x2}, x3={x3}, x4={x4}")
    base = [0]*16
    if x1 > 0:
        base[X1[0]] = x1
    total_configs = 0
    for _ in binary_distribute(X2, x2):
        for _ in binary_distribute(X3, x3):
            for _ in distribute(X4, x4):
                total_configs += 1
    checked = 0
    for d2 in binary_distribute(X2, x2):
        for d3 in binary_distribute(X3, x3):
            for d4 in distribute(X4, x4):
                cfg = base[:]
                for d in (d2,d3,d4):
                    for v, k in d.items():
                        cfg[v] += k
                start = tuple(cfg)
                checked += 1
                if checked % 100 == 0 or checked == total_configs:
                    print(f"Checked {checked}/{total_configs} configurations...")
                if not can_force_success(start):
                    print("COUNTEREXAMPLE FOUND:")
                    print(cfg)
                    break
\end{lstlisting}

\newpage
\subsection*{A4}
\label{app:A4}
This code outputs the $V$-sets distributions for Theorem 10.
\begin{lstlisting}
solutions_x1_0 = []
solutions_x1_1 = []
# Bounds
lower = 496
upper = 502
# Coefficients
coef1 = 80
coef2 = 40
coef3 = 20
coef4 = 10
coef5 = 8

##### upper bounds for levels #######
for x1 in range(0, 2):       
    for x2 in range(0, 5):
        for x3 in range(0, 9):
            for x4 in range(0, 9):
                for x5 in range(0, 65):
                    value = (coef1*x1 +
                             coef2*x2 +
                             coef3*x3 +
                             coef4*x4 +
                             coef5*x5)
                    if lower < value <= upper:
                        row = (x1, x2, x3, x4, x5, value)
                        if x1 == 0:
                            solutions_x1_0.append(row)
                        else:
                            solutions_x1_1.append(row)

def print_table(title, data):
    print(title)
    print("-" * len(title))
    print(f"{'x1':>3} {'x2':>3} {'x3':>3} {'x4':>3} {'x5':>3} {'value':>6}")
    for row in data:
        print(f"({row[0]:>3} ,{row[1]:>3} ,{row[2]:>3} ,{row[3]:>3} ,{row[4]:>3}), ")
    print(f"Total solutions: {len(data)}")
print_table("Solutions with x1 = 1", solutions_x1_1)
print_table("Solutions with x1 = 0", solutions_x1_0)


\end{lstlisting}
\newpage
\subsection*{A5}
\label{app:A5}
This code checks the solvability of the configurations for Theorem 10 Case 1.
\begin{lstlisting}
from collections import defaultdict, deque
from itertools import product

#### Graph #######
edges = [(1,2), (2,3), (2,4), (2,5), (2,6), (3,7), (3,9), (4,8), (4,10), (5,11), (5,13), (6,12), (6,14), (7,15), (8,16), (9,17), (10,18), (11,15), (12,16), (13,17), (14,18), (15,19), (16,19), (17,20), (18,20)]

graph = defaultdict(list)
for u, v in edges:
    graph[u-1].append(v-1)
    graph[v-1].append(u-1)
graph = dict(graph)

#### X-Groups #######
X1 = [1]               
X2 = [2,3,4,5]
X3 = [6,7,8,9,10,11,12,13]
X4 = [14,15,16,17]
X5 = [18,19]

##### Distribute pebbles ######
def binary_distribute(total, vertices):
    for bits in product([0, 1], repeat=len(vertices)):
        if sum(bits) == total:
            yield {vertices[i]: bits[i] for i in range(len(vertices))}
def distribute(total, vertices):
    if len(vertices) == 1:
        yield {vertices[0]: total}
        return
    v = vertices[0]
    for i in range(total + 1):
        for rest in distribute(total - i, vertices[1:]):
            d = {v: i}
            d.update(rest)
            yield d

#### Success States ######
def is_success(cfg):
    if any(cfg[v] >= 16 for v in X5):
        return True
    if any(cfg[v] >= 8 for v in X4):
        return True
    if any(cfg[v] >= 4 for v in X3):
        return True
    if any(cfg[v] >= 2 for v in X2):
        return True
    return False

##### Pebbling Step ######
def neighbours(cfg):
    for u in range(20):
        if cfg[u] >= 2:
            for v in graph[u]:
                new = list(cfg)
                new[u] -= 2
                new[v] += 1
                yield tuple(new)

###### Reachability search BFS #######
def can_force_success(start, max_states=200_000_000_000):
    seen = set()
    Q = deque([start])
    while Q:
        c = Q.popleft()
        if c in seen:
            continue
        seen.add(c)
        if is_success(c):
            return True
        if len(seen) > max_states:
            return False
        for nxt in neighbours(c):
            if nxt not in seen:
                Q.append(nxt)
    return False

#### Tuples #######
x_tuples = []
###### Loop ########
def run_search():
    for x1, x2, x3, x4, x5 in x_tuples:
        print(f"Checking tuple x1={x1}, x2={x2}, x3={x3}, x4={x4}, x5={x5}")
        base = [0]*20
        if x1 > 0:
            base[X1[0]] = x1
        total_configs = 0
        for _ in binary_distribute(x2, X2):
            for _ in binary_distribute(x3, X3):
                for _ in binary_distribute(x4, X4):
                    for _ in distribute(x5, X5):
                        total_configs += 1
        checked = 0
        for d2 in binary_distribute(x2, X2):
            for d3 in binary_distribute(x3, X3):
                for d4 in binary_distribute(x4, X4):
                    for d5 in distribute(x5, X5):
                        cfg = base[:]
                        for d in (d2, d3, d4, d5):
                            for v, k in d.items():
                                cfg[v] += k
                        start = tuple(cfg)
                        checked += 1
                        if checked % 100 == 0 or checked == total_configs:
                            print(f"Checked {checked}/{total_configs} configurations...")
                        if not can_force_success(start):
                            print("\ncounterexample FOUND:")
                            print("Tuple:", (x1, x2, x3, x4, x5))
                            print("Configuration:", cfg)
                            return  
    print("No counterexample found.")
run_search()
\end{lstlisting}
\newpage
\subsection*{A6}
\label{app:A6}
This code checks the solvability of the configurations for Theorem 10 Case 2.
\begin{lstlisting}
from collections import defaultdict, deque
from itertools import product

#### Graph #######
edges = [(1,2), (2,3), (2,4), (2,5), (2,6), (3,7), (3,9), (4,8), (4,10), (5,11), (5,13), (6,12), (6,14), (7,15), (8,16), (9,17), (10,18), (11,15), (12,16), (13,17), (14,18), (15,19), (16,19), (17,20), (18,20)]
graph = defaultdict(list)
for u, v in edges:
    graph[u-1].append(v-1)
    graph[v-1].append(u-1)
graph = dict(graph)

#### X-Groups #######
X1 = [1]  
X2 = [2,3,4,5]
X3 = [6,7,8,9,10,11,12,13]
X4 = [14,15,16,17]
X5 = [18,19]

##### Distribute pebbles ######
def binary_distribute(total, vertices):
    for bits in product([0, 1], repeat=len(vertices)):
        if sum(bits) == total:
            yield {vertices[i]: bits[i] for i in range(len(vertices))}
def distribute(total, vertices):
    if len(vertices) == 1:
        yield {vertices[0]: total}
        return
    v = vertices[0]
    for i in range(total + 1):
        for rest in distribute(total - i, vertices[1:]):
            d = {v: i}
            d.update(rest)
            yield d

#### Success States ######
def is_success(cfg):
    # Single-vertex conditions
    if any(cfg[v] >= 32 for v in X5):
        return True
    if any(cfg[v] >= 16 for v in X4):
        return True
    if any(cfg[v] >= 8 for v in X3):
        return True
    if any(cfg[v] >= 4 for v in X2):
        return True
    if any(cfg[v] >= 2 for v in X1):
        return True

    # Mixed single-vertex conditions
    if any(cfg[v] >= 16 for v in X5) and any(cfg[v] >= 8 for v in X4):
        return True
    if any(cfg[v] >= 16 for v in X5) and any(cfg[v] >= 4 for v in X3):
        return True
    if any(cfg[v] >= 16 for v in X5) and any(cfg[v] >= 2 for v in X2):
        return True
    if any(cfg[v] >= 8 for v in X4) and any(cfg[v] >= 4 for v in X3):
        return True
    if any(cfg[v] >= 8 for v in X4) and any(cfg[v] >= 2 for v in X2):
        return True
    if any(cfg[v] >= 4 for v in X3) and any(cfg[v] >= 2 for v in X2):
        return True

    # Two-vertex conditions
    if sum(1 for v in X5 if cfg[v] >= 16) >= 2:
        return True
    if sum(1 for v in X4 if cfg[v] >= 8) >= 2:
        return True
    if sum(1 for v in X3 if cfg[v] >= 4) >= 2:
        return True
    if sum(1 for v in X2 if cfg[v] >= 2) >= 2:
        return True
    return False

##### Pebbling Step ######
def neighbours(cfg):
    for u in range(20):
        if cfg[u] >= 2:
            for v in graph[u]:
                new = list(cfg)
                new[u] -= 2
                new[v] += 1
                yield tuple(new)

###### Reachability search BFS #######
def can_force_success(start, max_states=200_000_000_000):
    seen = set()
    Q = deque([start])
    while Q:
        c = Q.popleft()
        if c in seen:
            continue
        seen.add(c)
        if is_success(c):
            return True
        if len(seen) > max_states:
            return False
        for nxt in neighbours(c):
            if nxt not in seen:
                Q.append(nxt)
    return False

#### Tuples #######
x_tuples = []

###### Loop ########
def run_search():
    for x1, x2, x3, x4, x5 in x_tuples:
        print(f"Checking tuple x1={x1}, x2={x2}, x3={x3}, x4={x4}, x5={x5}")
        base = [0]*20
        if x1 > 0:
            base[X1[0]] = x1
        total_configs = 0
        for _ in binary_distribute(x2, X2):
            for _ in binary_distribute(x3, X3):
                for _ in binary_distribute(x4, X4):
                    for _ in distribute(x5, X5):
                        total_configs += 1
        checked = 0
        for d2 in binary_distribute(x2, X2):
            for d3 in binary_distribute(x3, X3):
                for d4 in binary_distribute(x4, X4):
                    for d5 in distribute(x5, X5):
                        cfg = base[:]
                        for d in (d2, d3, d4, d5):
                            for v, k in d.items():
                                cfg[v] += k
                        start = tuple(cfg)
                        checked += 1
                        if checked % 100 == 0 or checked == total_configs:
                            print(f"Checked {checked}/{total_configs} configurations...")
                        if not can_force_success(start):
                            print("counterexample:")
                            print("Tuple:", (x1, x2, x3, x4, x5))
                            print("Configuration:", cfg)
                            return  
    print("No counterexample found.")
run_search()
\end{lstlisting}
\newpage
\subsection*{Code A7}
\label{app:A7}
This code finds the upper pebbling bound obtained from tree strategies.
\begin{lstlisting}
import math
##### general neighbourhood sizes ####
def calculate_neighbourhoods(t):
    neighbourhoods = []
    for d in range(1, t + 1):
        f_val = math.floor(d / 2)
        c_val = math.ceil(d / 2)
        binom_floor = math.comb(t, f_val)
        binom_ceil = math.comb(t+1, c_val)
        product = binom_floor * binom_ceil
        neighbourhoods.append(product)
    return neighbourhoods
##### distance based neighbourhood sizes ######
def calculate_distneighboursodd(t):
    oddneighbourhoods = []
    for d in range(1, t):
        f_val = math.floor(d / 2)
        c_val = math.ceil(d / 2)
        odd_binom_floor = math.comb(t, f_val)
        odd_binom_ceil = math.comb(t, c_val-1)
        product1 = odd_binom_floor * odd_binom_ceil
        oddneighbourhoods.append(product1)
    lastcoeff1 = math.comb(t, math.floor(t / 2)) * math.comb(t, math.ceil(t / 2))
    lastcoeff2 = math.comb(t, math.floor(t / 2)) * math.comb(t, math.ceil(t / 2)-1)
    oddneighbourhoods.append(lastcoeff1)
    oddneighbourhoods.append(lastcoeff2)
    return oddneighbourhoods
def calculate_distneighbourseven(t):
    evenneighbourhoods = []
    for d in range(1, t):
        f_val = math.floor(d / 2)
        c_val = math.ceil(d / 2)
        
        even_binom_floor = math.comb(t, f_val)
        even_binom_ceil = math.comb(t, c_val-1)
        product2 = even_binom_floor * even_binom_ceil
        evenneighbourhoods.append(product2)
    lastcoeff4 = math.comb(t, math.floor(t / 2)) * math.comb(t, math.ceil(t / 2))
    lastcoeff3 = math.comb(t, math.floor(t / 2)) * math.comb(t, math.ceil(t / 2)-1)
    evenneighbourhoods.append(lastcoeff3)
    evenneighbourhoods.append(lastcoeff4)
    return evenneighbourhoods
##### vertex weights #####
def weights(t):
    weightslist = []
    for d in range(1, t + 2):
        we = (t + 1) * 2**(t + 1 - d)
        weightslist.append(we)
    return weightslist
#### can change for desired t value ####
t_value = 40
n = calculate_neighbourhoods(t_value)
todd = calculate_distneighboursodd(t_value)
teven = calculate_distneighbourseven(t_value)
w = weights(t_value)
##### coefficient calculations #####
coefficients = []
for d in range(t_value - 1):
    cd = (todd[d] * w[d]) / n[d]
    coefficients.append(cd)
lastcoeffodd = (todd[t_value-1] * w[t_value-1] + todd[t_value] * w[t_value]) / n[t_value-1]
lastcoeffeven = (teven[t_value-1] * w[t_value-1] + teven[t_value] * w[t_value]) / n[t_value-1]
if t_value % 2 == 0:
    coefficients.append(lastcoeffeven) 
else:
    coefficients.append(lastcoeffodd) 
denominator = min(coefficients)
weightssum = []
for d in range(t_value):
    oneweight = coefficients[d] * n[d]
    weightssum.append(oneweight)
##### bound calculation #####
numerator = sum(weightssum)
bound1 = math.floor(numerator / denominator) + 1
print(bound1)
\end{lstlisting}

\end{multicols}

\end{document}